\documentclass[11pt]{amsart}
\usepackage[T1]{fontenc}
\usepackage{lmodern,amsmath,amssymb}
\usepackage{microtype}
\usepackage[a4paper,hmargin=22mm,vmargin=23mm]{geometry}
\usepackage[hidelinks]{hyperref}
\newtheorem{theorem}{Theorem}
\newtheorem{lemma}[theorem]{Lemma}
\newcommand{\tw}{\operatorname{tw}}
\newcommand{\dtw}{\operatorname{dtw}}
\title{A fixed point proof of the directed grid theorem}
\author{Yongqi Luo}
\address[Yongqi Luo]{School of Science, Jimei University, Xiamen, Fujian, 361021, P. R. China}
\email{\href{mailto:luoyongqi777@outlook.com}{luoyongqi777@outlook.com}}

\author{Mi Pan}
\address[Mi Pan]{School of Science, Jimei University, Xiamen, Fujian, 361021, P. R. China}
\email{\href{mailto:953428148@qq.com}{953428148@qq.com}}

\author{Yueqiang Zhao}
\address[Yueqiang Zhao]{School of Mathematics and Statistics, Xinyang Normal University,
  \newline\hspace*{\parindent}Xinyang, 464000, P. R. China}
\email{\href{mailto:yueqiangzhao@163.com}{yueqiangzhao@163.com}}

\thanks{This work was supported by the National Natural Science Foundation
of China (Grant No.~12301040) and the Nanhu Scholars Program for Young
Scholars of Xinyang Normal University (Grant No.~2021030).}
\hypersetup{
  pdftitle={A fixed point proof of the directed grid theorem},
  pdfauthor={Yongqi Luo, Mi Pan, and Yueqiang Zhao}
}
\date{}
\begin{document}
\begin{abstract}
We show that directed treewidth at least \(Ck^{92}\log^{15}(2k)\)
forces a cylindrical grid of order \(k\) as a butterfly minor, for an
absolute constant \(C\). A fixed point matches the endpoint laws of
successive flows. A uniform routing estimate serves both to find and
to close a path of well-linked sets. To extract the grid, we track the
positions of just two labelled paths. As a consequence, if \(\nu(D)\)
is the maximum number of disjoint directed cycles and \(\tau(D)\) is
the minimum size of a feedback vertex set, then
\(\tau(D)=O((\nu(D)+1)^{93}\log^{15}(2\nu(D)+2))\).
\end{abstract}
\maketitle

\section{The theorem}
Kawarabayashi and Kreutzer \cite{KK} proved the directed grid theorem.
Hatzel, Kreutzer, Garlet Milani and Muzi \cite{I,II} gave an elementary
bound and Campos, Ibiapina, Lopes, Nogueira and Sau
\cite[Theorem~1.1]{CILNS} an \(O(k^{20\,031\,568})\) bound in their first version.

\begin{theorem}\label{main}
There is a function \(F(k)=O(k^{92}\log^{15}(2k))\) such that
for \(k\ge2\) every finite digraph \(D\) of directed treewidth
\(\dtw(D)\ge F(k)-1\) contains the cylindrical grid \(G_k\)
as a butterfly minor.
\end{theorem}

Digraphs are finite, without loops or parallel arcs but possibly with
opposite arcs. Deleting loops and redundant parallel arcs preserves
normality in arboreal decompositions and hence directed treewidth.
In \(G_k\) each of \(k\) disjoint directed cycles meets \(2k\)
disjoint directed paths once each in cyclic order \(1,\ldots,2k\).
The paths traverse the cycles alternately in orders \(1,\ldots,k\)
and \(k,\ldots,1\). Arcs join consecutive crossings. Butterfly minors
allow vertex and arc deletions and contractions of arcs whose tail has
outdegree one or whose head has indegree one, with loops deleted and
parallel arcs merged after each contraction.

If \(d^+(v)=d^-(v)\le\Delta\) at every vertex, it suffices that the
underlying graph \(UD\) has treewidth at least \((2\Delta+1)F(k)-1\),
since \(\tw(UD)+1\le(2\Delta+1)(\dtw(D)+1)\) by
\cite[Proposition~2.2]{JRST}. A \(b\)-linkage consists of \(b\)
vertex-disjoint directed paths, possibly trivial. The union of two
linkages with distinct terminals and a third linking their ends back to
their starts satisfies this condition with \(\Delta=3\), counting multiplicity.

A path of well-linked sets of width \(w\) has disjoint clusters with
disjoint \(w\)-sets of inputs and outputs. Equal-sized subsets link
inside each cluster from inputs to outputs with free pairing.
Pairwise vertex-disjoint linkages join all outputs to the next inputs,
meeting clusters only at their respective ends. Define cycles similarly,
including a last-to-first linkage. Length counts clusters. Restricting
each join independently to a smaller number of paths reduces width,
with the corresponding port sets restricted at both ends. We use
Menger's theorem in its vertex form, allowing deletions of terminals.
All graphs, paths and families used below are finite; disjointness
always means vertex-disjointness.

We follow \cite{I,II}, drawing on ordered intersections and reserved
paths from \cite{CILNS}. A fixed point lets us optimize flows jointly
when one determines the supplies of another. Unless the grid embeds
directly, flow exchange gives ordered intersections from which we
build a path of well-linked sets. We close it by routing through
short blocks and extract the grid by tracking two labels at a time.

Table~\ref{tab:bounds} compares our bounds with those in
\cite[Theorems~1.2--1.4]{CILNS} (version~1). Stage~1 combines
Section~\ref{start} and Lemmas~\ref{first}, \ref{dense} at
\(\delta=1/(10^3h)\): for width \(W\) and length \(p\), it allows
instead a butterfly minor \(H\) of maximum total degree three and
\(|V(H)|+|E(H)|\le h\). Stage~2 requires a return linkage of a
prescribed size \(r\le W/2\), rather than reverse well-linkedness of
the outer interfaces. The intermediate statements thus differ.

\begin{table}[ht]
\centering
\caption{Upper bounds, with the common \(O(\cdot)\) omitted.}
\label{tab:bounds}
\small
\setlength{\tabcolsep}{5pt}
\renewcommand{\arraystretch}{1.0}
\begin{tabular}{@{}lll@{}}
\hline
Quantity & Campos et al.~\cite{CILNS} & This paper \\
\hline
Stage 1: directed treewidth & \(W^{4512}p^{5164}\) &
 \(W^2p^6h^4\log^5(2Wph)\) \\
Stage 2: width & \(w^{29}\ell^{30}\) & \((w\ell)^4\log^2(2w\ell)\) \\
Stage 2: length & \(w^{23}\ell^{24}\) & \(w\ell\log(2w\ell)\) \\
Stage 3: width & \(k^{20}\) & \(k^2\) \\
Stage 3: length & \(k^{58}\) & \(k^4\) \\
Final grid threshold & \(k^{20\,031\,568}\) & \(k^{92}\log^{15}(2k)\) \\
\hline
\end{tabular}
\end{table}

\section{Two windows for one cluster}\label{order}
Fix disjoint subgraphs called windows in order. On at most \(n\)
disjoint paths called lines designate at most one segment per line per
window, in window order. Between segments a line visits only intervening windows.
In window \(I\) with \(y_I\) segments take paths called crossers
of total weight \(e_I\), with nonnegative weights summing to at most
one at each vertex. Each lists the lines whose segments it meets,
in order of first contact. Entries inherit the crosser's weight.

\begin{lemma}\label{grow}
Let \(w,\ell\ge2,\ L=\ell+1,\ t\ge128\sqrt{wLn}\).
Either there is a path of \(\ell\) well-linked clusters of width \(w\),
or there are sets \(D_I\) of lines with \(\sum_I|D_I|\le4Ln\)
such that entries outside \(D_I\) in window \(I\) have total weight
at most \(te_I+128wLy_I^2/t\).
The path uses only crossers and designated segments in selected
windows and lines joining successive selected windows. Its first
inputs start distinct designated segments in the first cluster's first
window and its last outputs end such segments in the last cluster's
last window.
\end{lemma}
\begin{proof}
Call \((x,y)\) good in a window if lists of total weight at least
\(w\) contain \(x\) before \(y\), bad otherwise. Delete entries with
more than \(d=t/(128L)\) bad successors. Summing over bad pairs
bounds the weight deleted by \(wy_I^2/d\). Keep all witnesses to
goodness. Starting with \(D_I=\varnothing\), scan the shortened lists.
Whenever a list has at least \(t\) lines outside \(D_I\), record
their sublist and add them to \(D_I\). The remaining uncovered
entries weigh at most \(te_I\).
The \(M\) records have total unweighted length \(s=\sum_I|D_I|\ge Mt\).

Put \(P=2\ell+1,\ K=4w\). A cut of a record separates a prefix
from a suffix (either may be empty). A sequence starts at any cut.
A move chooses \(K\) lines in the current suffix and a cut in a
record of a strictly later window whose prefix contains these lines.
The chosen set becomes the incoming set at the new cut. If the current
cut has an incoming set \(A\), require that each chosen line \(y\)
have at most \(K/16\) predecessors \(x\in A\) for which \((x,y)\)
is bad in the current window. There is no restriction on the first
move. Moving a cut to the right within its own record preserves any
sequence ending there, with its incoming set unchanged.

Suppose \(P\) moves use sets \(E_0,F_1,E_1,\ldots,F_\ell,E_\ell\).
Choose \(w\) lines in each \(E_{j-1}\) with at most \(K/4\) bad
successors in \(F_j\), possible since at most \(K^2/16\) pairs
are bad. Choose any \(w\) in \(E_\ell\). In the two windows of the
move on \(F_j\) take the chosen segment starts of \(E_{j-1}\) and
ends of \(E_j\) as ports. Include their segments, both sets of
crossers and the \(K\) lines of \(F_j\) through and between the windows.

After fewer than \(a\le w\) deletions one of any \(a\) input segments
and one of any \(a\) output segments survive. For their lines \(x,y\) at least
\(K-K/4-K/16\ge w\) middle lines \(z\) have \((x,z)\) and \((z,y)\)
good in the respective windows. One such line survives, as does a
crosser for each pair since deletions destroy weight less than \(w\).
This gives reachability and hence the linkages by Menger. Join clusters on
the chosen lines of \(E_j\).
Consecutive moves use disjoint sets of lines at their common cut,
since the incoming set lies in the prefix and the outgoing set in the
suffix. The clusters use disjoint pairs of windows; their middle line
segments and joining lines occupy the corresponding disjoint intervals
in the window order, with only the prescribed common endpoints.
Thus the construction satisfies the disjointness requirements for a
path of well-linked sets.

If no such sequence exists, give each cut height one plus the maximum
number of moves ending there. Heights lie in \([P]\) and are
nondecreasing along a record. For each \(v\in[P]\) fix a witnessing
sequence at the first cut of height at least \(v\) per record, if it
exists. Its incoming lines have at most \(Kd\) bad successors in
that suffix, counted with multiplicity: every incoming entry survived
the initial deletion, and precedes every suffix entry in the original
list. Ignore the at most \(16d\) suffix entries having more than
\(K/16\) bad predecessors in this incoming set. Do this for all
\(v\), retaining the original heights. At most \(16dP\) entries are
ignored per record.

Number records in window order and write \(h_i(x)\) for the height
of the cut immediately before \(x\) in record \(i\). For \(i<j\)
and \(v\in[P]\), at most \(K\) common nonignored lines satisfy
\(h_i(x)\ge v\ge h_j(x)\). Otherwise, the records lie in different
windows (records in one window have disjoint line sets). All these
lines lie in the suffix of the fixed cut for \(i,v\) and meet its
incoming-set restriction. The first \(K\) of them in \(j\) permit
one more move to the cut before the \((K+1)\)st. That cut has
height at least \(v+1\), a contradiction. Summing over \(v\) gives
\(\sum_x(h_i(x)-h_j(x)+1)_+\le KP\), where the sum is over common
nonignored lines and \(z_+=\max(z,0)\).

Put \(\lambda=\sqrt{KP/n}\). For uniform \(\rho\in[1,2]\) group
entries by \((x,\lfloor h_i(x)+\rho\lambda i\rfloor)\), giving at most
\(n(P+2\lambda M)\) classes. For \(r=\lambda(j-i)>0\) a collision
requires \(|h_i(x)-h_j(x)-\rho r|<1\). The corresponding summand above is then
a positive integer greater than \(r\), and the admissible \(\rho\)
occupy length at most \(2/r\). Thus the expected count for \(i,j\)
is at most \(KP\min\{1,2/r^2\}\). Summing gives at most
\(KPM\sum_{a\ge1}\min\{1,2/(\lambda a)^2\}\le3KPM/\lambda\)
by integrating from zero. Each entry beyond the first in its class
costs a collision. Restoring ignored entries yields
\(s\le Pn+M(5\sqrt{KPn}+16dP)\le2Ln+Mt/2\le2Ln+s/2\).
\end{proof}

\section{Ordering the intersections}
A linkage of \(c\) rows is minimal relative to a base \(B\) if
in their union each nonbase row arc is necessary to link the terminal
sets. For \(B'\subseteq B\) minimize counts outside \(B,B'\)
lexicographically to obtain both minimalities, since rerouting with
\(B'\) adds no arc outside \(B\).
In the union with \(B\) let \(A,Z\) be the row starts and ends.
For \(U\) disjoint from \(Z\) put \(\partial U=(A\cup N^+(U))\setminus U\).
This boundary contains the first vertex outside \(U\) of every row.
Call \(U\) tight if \(|\partial U|=c\). Then \(U\) is a prefix on
each row, since re-entry forces a second exit. It is a suffix on
each base path avoiding \(\partial U\). Tight sets are closed under
unions and intersections by submodularity of \(|A\cup U\cup N^+(U)|-|U|\).

Every nonbase row arc \(xy\) has a tight set containing \(x\)
but missing \(y\). Deleting the arc gives by Menger an \(A\)--\(Z\)
separator of size at most \(c-1\). The other \(c-1\) rows survive,
so the separator consists of one vertex per other row and misses the
row of \(xy\). After both deletions the set reachable from surviving
starts contains \(x\) but misses \(y\), which still reaches \(Z\).
Its original boundary lies in the separator together with \(y\), so
it is tight.

Adjoin the full set with empty boundary. In a maximal chain from
\(U_0=\varnothing\) to \(U_s=V\) give vertices their entry times.
These increase weakly on rows and strictly on nonbase arcs \(xy\).
Otherwise intersect the first set containing both ends with the tight
set above and unite with its predecessor to insert a step.

Call two linkages \emph{ordered} if, in each strong component of
their union with the second reversed, the arcs of the two linkages
in their original directions induce an acyclic digraph.
\begin{lemma}\label{dense}
Let \(w,\ell\ge2,\ L=\ell+1,\ 0<\delta\le1\). Put
\[
 B=2^{\lceil\log_2(2^{16}L^2/\delta)\rceil},\quad J=1+\log_2 B,\quad
 \eta=\frac{\delta}{2^{12}LJ},\quad
 R=\left\lceil\frac{2^{16}wL}{\eta^2}\right\rceil.
\]
Let linkages of \(r\) rows and \(h\) columns, \(r,h\ge R\), have at least
\(\delta rh\) meeting pairs. Assume
\begin{enumerate}
\item the linkages are ordered, or
\item the paths are portions of distinct members of two respective
linkages, the first of size \(c\) and minimal relative to the second,
with \(\delta=1/(128w)\) and \(h\ge 4Bc/L\).
\end{enumerate}
Their union contains a path of \(\ell\) well-linked clusters of width
\(w\). First inputs and last outputs each lie on distinct paths of one
family, inputs first on shared paths. Strict entry prefixes and exit
suffixes miss the construction, as do \(w\) entire opposite portions in case 2.
\end{lemma}
\begin{proof}
Subdivide windows for \(J-1\) rounds, starting with \(M=\lceil\delta rh\rceil\)
marks. Ignore empty windows. Each window has at most three children.

\emph{Case 1.}
Mark one meeting per pair for \(M\) pairs. Rows follow the topological
order of mixed strong components and columns its reverse. Within each
component both follow the topological order of the original arcs.
Isolate the component of a median mark, keeping the two sides separately.
Inside isolated components bisect marks in internal order. Each branch
halves up to rounding with at most one exception, leaving at most
\(\lceil2M/B\rceil\) marks per leaf. Each family visits the windows at a
level in a common order, at most once each. Use one piece per path
and call all visits ordinary.

\emph{Case 2.}
Time the full rows relative to the full columns. At each time a row
follows only base arcs, so meets the given columns in at most one
segment, a contact. For each time prefix list the contacts afresh in
path order. In a family of size \(n\) facing \(n'\) paths, end a
piece whenever it has met \(b=\lceil n'/(16w)\rceil\) distinct
opposite paths. Stop at the first prefix giving either family at least
\(n/8\) full pieces, or at the end. Write \(\sigma\) for the last
time of this prefix; all subsequent windows, line spans and crossers
are restricted to \(U_\sigma\). Include remainders. The full
pieces give at least \(nb/8\ge\delta rh\) meeting pairs of pieces
if the quota is reached. Otherwise the original pairs suffice.
Mark a contact for each of \(M\) distinct pairs of pieces.

The last time appends at most one contact per row, giving at most
\(9r/8\) pieces including remainders. On columns it inserts at most
\(r\) contacts. Full pieces containing none are disjoint qualifying
intervals of the old lists, where earliest ends maximize their number.
Thus there are at most \(9h/8+r\le5h/4\) column pieces since \(r\le c\le h/8\).

Split after a median mark's time. Each time contributes at most
\(r\) marks, so each child has at most half plus \(r\), leaving at
most \(M/B+2r\) per leaf. Both cases give at most \(4\delta rh/B\)
as \(\delta h\ge2B\).

For a time interval \([a,b]\subseteq[1,\sigma]\) use the window
induced by \(U_b\setminus U_{a-1}\). A segment is a maximal subpath in that
window. On columns together there are at most \(2c\) segments
beyond their first visits. Indeed a gap between consecutive visits
either exits \(U_b\) or returns from \(U_{a-1}\); an arc leaving
either sublevel enters its boundary. Charge each gap to such a
boundary vertex. Distinct gaps on disjoint columns have distinct
charges (if necessary distinguish the two boundaries).
A column avoiding both boundaries has each sublevel as a suffix,
so visits at most once, with all earlier vertices above the interval
and later ones below it. The same assertions apply to portions of
columns.

Count a visit per piece having a contact in the window. It is
ordinary if it is the only piece of its path there and, for a column,
the given portion misses both boundaries. Per level at most \(3Ln\)
visits are exceptional. Indeed for \(d\ge2\) visiting pieces charge
\(d\le2(d-1)\) to changes of piece within segments and to extra
segments. Changes total at most \(5n/4\) by disjointness of windows.
Columns add at most \(4Bc\) for extra segments and \(2Bc\) for
single visits hitting boundaries, with \(Bc\le Lh/4\).

In case 2 reserve \(w\) paths of each family uniformly without
replacement. A piece consists of an interval in the contact list
of its path, meeting at most \(b=\lceil n'/(16w)\rceil\) distinct
opposite paths in the time prefix. Discard each piece lying on a
reserve or meeting one anywhere in that prefix, with probability at
most \(w/n+wb/n'\le1/4\). Thus at least half the marks in expectation
have both pieces intact. Fix such a choice. In case 1 keep all marks.

\emph{Counting at a level.}
Call a piece active in a window if it has a surviving mark there.
Let \(a,e\) count active row and column pieces, respectively.
Apply Lemma~\ref{grow} in both directions, using each family in turn
as lines. For each intact piece take the span along its original path
from its first to its last ordinary active segment, designating each
of these full segments. Omit empty spans. In case 2 read windows in
increasing time on rows and decreasing time on columns. For an
ordinary column visit the two sublevels are suffixes on the portion,
and for a row they are prefixes. Consequently the part of a line
between two designated segments meets only intervening windows,
and the entire span stays in the time prefix. Ordinary segments
contain contacts of only their own piece; the intervals of contacts
of different pieces on the same path are disjoint. Their spans are
therefore disjoint, and every contact in a span is a contact of its
intact piece. It follows that the lines miss both reserves.

Use opposite active pieces as crossers of weight one. In case 1 take their
segments and read \(c=0\). In case 2 span each piece's contacts
within each segment. These disjoint intervals miss the reserves
and number at most \(a\) on rows and \(e+2c\) on columns, since each
gap splits at most one piece. Marks with ordinary line visits give
distinct entries.

A path from Lemma~\ref{grow} suffices. Each of its two end interfaces
uses at most one designated segment per original path. In case 1 the
common window order keeps the strict prefixes before the first inputs
and the strict suffixes after the last outputs disjoint from all
selected windows and joins. In case 2 the prefix/suffix property at
the two boundaries of each ordinary end visit gives the same conclusion
on the given portions. The strict prefixes and suffixes also miss any
part of a join between selected windows, since joins are confined to
the intervening time ranges (or windows in case 1).
Otherwise for a family of size \(n\) use the lemma with at most
\(2n\) lines and \(t=\eta n\), allowed by \(n\ge R\).
Retain selected pieces and exceptional active visits in each window,
at most \(8Ln+3Ln=11Ln\) in total. Erase a mark unless both pieces
are retained there. Each retained piece passes to at most three children,
so active counts sum to at most \(33Ln\) per level.

\emph{Loss of marks.}
Write \(\alpha=a/r,\ \beta=e/h\) per window. A lost mark has
an unretained ordinary end. Dividing by \(rh\), Lemma~\ref{grow}
bounds row losses by \(\eta(\beta+2c/h)+128wL\alpha^2/(\eta h)
\le\eta(\beta+2c/h+\alpha)\) since \(\alpha\le5/4,\ h\ge R\).
Columns cost at most \(\eta(\alpha+\beta)\). As \(2Bc/h\le L/2\)
in case 2, the total loss is at most \(133\eta LJ<\delta/8\).
For the final retained fractions \(\alpha',\beta'\), the surviving
mass is bounded by
\[
 \sum\min\{4\delta/B,\alpha'\beta'\}
 \le 2\sqrt{\delta/B}\sum\sqrt{\alpha'\beta'}
 \le22L\sqrt{\delta/B}<\delta/8
\]
by Cauchy--Schwarz. We started with at least \(\delta/2\), a contradiction.
\end{proof}

\section{Three steps and a fixed point}\label{start}
A set is linked if its disjoint equal-sized subsets link in either direction.
For \(\dtw(D)\ge3s-1\), \(s\ge2\), \cite[Definition~2.16 and
Theorem~2.17]{CLMS} gives \(2s-1\)
points of which some strong component retains at least \(s\) after
any fewer than \(s\) deletions. A minimum hitting set \(T\) of the
strong subgraphs containing at least \(s\) points thus has size at
least \(s\). After \(j<|T|\) deletions surviving members intersect
pairwise. Their strong component contains all but at most \(j\) vertices
of \(T\), since those inside together with the deletions hit the family.
Hence \(T\) is linked by Menger.

\emph{Uniform demands.}
Through a path of at least \(\lceil\log_2 m\rceil\) well-linked clusters of width
\(m\ge2\) joined by single arcs we can route independent uniform
ends with visit probabilities at most \(2/m\). Mix paths separately
per endpoint pair. If the compact convex load set misses the box
\(x_v\le2/m\), strict separation gives nonnegative vertex costs of
sum one with mean minimum cost above \(2/m\).

Give corresponding ports across joins the same index. Let \(d(x,y)\) be
the minimum cost through
the chain from \(x\) to \(y\). For each output \(y\) start with the
mean-zero function \(f_y(x)=m^{-1}\sum_z d(z,y)-d(x,y)\).
Across a cluster of total cost \(C\) send each \(f\) to
\(g(t)=\min_x(f(x)+c(x,t))\), using minimum internal costs \(c\).
If \(f\) has mean at most \(h\), link the lowest inputs to the outputs
with \(g>h\), taking equally many. Their input mean is at most \(h\),
so summing along disjoint paths gives \(\sum_t(g(t)-h)_+\le C\).
Take pointwise maxima in pairs, carrying a singleton forward.
Each maximum has mean at most \(h+2C/m\), by adding the two
bounds on positive deviations. After all clusters one function remains,
of mean at most \(2/m\). By monotonicity its value at \(y\) dominates
\(\min_x(f_y(x)+d(x,y))\), the mean cost to \(y\). Averaging over
\(y\) gives a contradiction.

For disjoint \(m\)-sets \(A,C\) in a linked set, alternate them
as interfaces in the least odd number of copies of \(D\) allowed
above, joining corresponding vertices. Project back and erase loops.
This routes uniform demands on \(A\times C\) with loads at most
\(4\lceil\log_2(2m)\rceil/m\).

\begin{lemma}\label{first}
Let \(b,h\ge2\) be integers and \(T\) a linked set in \(D\) of size at least
\(C_0 b^2\log(2b)\) for a sufficiently large absolute \(C_0\).
Either every loopless digraph \(H\) with \(|V(H)|+|E(H)|\le h\)
and maximum total degree at most three is a butterfly minor of \(D\),
or two ordered \(b\)-linkages with ends in \(T\) have at least
\(b^2/(10^3h)\) meeting pairs.
\end{lemma}
\begin{proof}
Suppose the second alternative fails. Put \(\delta=1/(10^3h)\).
Take disjoint sets \(U,A,C\) in \(T\) of sizes \(n=4b,m,m\) with
\(8nb\lceil\log_2(2m)\rceil\le m=O(b^2\log(2b))\).
Write \(\pi\) for uniform laws. For a stochastic matrix \(M\)
from \(U\) to \(A\) with column sums \(n/m\) prescribe
\[
 \pi_U\longrightarrow\pi_A,\qquad
 M(u,\cdot)\longrightarrow\pi_C\quad(u\in U),\qquad
 \pi_C\longrightarrow\pi_U .
\]
For each of these \(n+2\) colours choose a random \(b\)-linkage whose
uniform member has the given marginals. Unused terminals may be internal.
Minimize expected total length subject to expected load at most one
per vertex, counting all paths of all colours.

For each outer colour link to or from a uniform \(n\)-subset of
the larger set and retain \(b\) paths uniformly, costing together
at most \(2b/n=1/2\) in load. For colour \(u\) use the uniform
demand routing conditional on each start \(x\), with supply
\(bM(u,x)\). These supplies sum to \(bn/m\) per start, giving
total middle load at most \(4bn\lceil\log_2(2m)\rceil/m\le1/2\).
For a colour let its load at a vertex be the incoming arc flow plus
its supply there. Cancel directed cycles of each colour, preserving
its supplies and demands and never increasing any load. Split vertices
with unit capacities and attach a source and sink by unit arcs at
allowed terminals. The resulting flow of value \(b\) is a convex
combination of integral flows of value \(b\) in this network: here
only the total value, not the individual terminal marginals, is fixed
in the integral flow polytope. Acyclicity of the support makes each
integral flow a \(b\)-linkage. The original terminal marginals and
loads are recovered in expectation. This proves feasibility for every
\(M\), and also shows that any coloured arc flows with the prescribed
balances and total load at most one can be turned into feasible
linkage distributions with no increase in total length.

\emph{Exchange.}
Cancellation and the preceding decomposition make each optimal
colour support acyclic. For distinct colours take red forward and
blue backward, retaining colour labels on the arcs. Around a mixed
cycle subtract flow from red and add it to blue on the red forward
arcs, and do the reverse on the original blue arcs. The balance of
each colour is unchanged, since the changes form a circulation in
the mixed digraph. The total flow on every original arc is unchanged,
as are the total loads and cost. In a mixed strong component use one
such cycle through every reversed blue arc internal to the component,
with transfers sufficiently small in total that all original positive
flows remain positive. Now all original internal arcs carry positive
red flow in their original directions. If these arcs contained a
directed cycle, cancelling it and decomposing the new flows would give
feasible linkage distributions of smaller cost. This contradicts
optimality. Restriction to two supported linkages only refines mixed
strong components, so they are ordered. For two linkages of one colour
the assertion follows directly from acyclicity.

\emph{Consistency.}
Let \(\mathcal M\) be the compact convex polytope of the stochastic
matrices with the stipulated column sums. For \(M\in\mathcal M\),
let \(\Phi(M)\) consist of the first-colour conditional end matrices
of all optimal linkage distributions for \(M\). Since the start
law is uniform, these conditional matrices are linear functions of
the linkage probabilities and belong to \(\mathcal M\). Feasibility
and linearity show that \(\Phi(M)\) is nonempty, compact and convex.
The jointly feasible pairs \((M,\text{linkage probabilities})\) form
a compact polytope: all marginal, load and normalization conditions
are linear. Projecting its cost epigraph onto the matrix and cost
coordinates expresses the minimum cost, on \(\mathcal M\), as the
maximum of finitely many affine functions. In particular it is
continuous, including at the boundary. If \(M_i\to M\) and
\(M'_i\in\Phi(M_i)\) with \(M'_i\to M'\), a convergent subsequence
of the optimal distributions has a feasible limit of minimum cost
for \(M\), and its conditional matrix is \(M'\). Thus \(\Phi\) has
a closed graph. Kakutani's theorem \cite{Kakutani} gives
\(M^*\in\Phi(M^*)\), i.e., an optimum realizing its own \(M\).

From a uniform \(u\in U\) sample successive paths conditional on
starting at the current vertex, using colour \(u\) in the middle.
Given \(u\), the arrivals have laws \(M(u,\cdot),\pi_C,\pi_U\) in
turn. Thus the ends are independent and each step, unconditionally,
is a mixture of uniform members of supported linkages. Two independent
walks meet with probability at most \(9\delta\), by summing over the
nine pairs of steps.

\emph{Embedding.}
Give each isolated vertex of \(H\) a pendant arc, leaving at most
\(h\) arcs. Subdivide each arc twice. Assign independent uniform roots
in \(U\) to all vertices of this subdivision and route each arc by a
three-step walk with the conditional distribution just constructed,
given its two assigned roots; erase loops. These conditional laws
exist for all endpoint pairs because the joint endpoint law is
uniform on \(U\times U\). Use independent randomness for the arcs
conditional on the roots. A meeting of two nonincident arc routes has
probability at most \(9\delta\), since their endpoints and routing
randomness are independent. Such an event is jointly independent of
all events avoiding its four subdivision vertices. Each arc touches
at most four arcs including itself, since one end has degree two.
Thus at most \(8\cdot3h\) events use the four vertices, including the
event itself. As \(4\cdot9\delta\cdot24h<1\), the local lemma
\cite{EL} gives routes with no meetings between nonincident arcs.

At each vertex before subdivision unite the routes on its incident outer arcs.
These sets are disjoint. Middle routes are disjoint and miss unrelated
sets. Trim each at its first target hit and last preceding source hit,
necessarily on its own outer routes by nonincidence. Thus arrivals
reach the root and the root reaches departures. With at most one
departure keep an in-tree to it or to the root if none. Otherwise
keep an out-tree from the unique arrival or the root if none.
Contract the trees by unique outgoing or incoming arcs, suppress
subdivisions and remove the pendant additions.
\end{proof}

\section{Making the returns exterior}\label{close}
\begin{lemma}\label{closing}
For \(w,\ell\ge2\) there are integers \(r,W,p\) with \(W\ge2r\),
\(W=O((w\ell)^4\log^2(2w\ell))\) and \(p=O(w\ell\log(2w\ell))\)
such that a path of \(p\) well-linked clusters of width \(W\) with
\(r\) disjoint returns from last outputs to first inputs contains a
cycle of \(\ell\) well-linked clusters of width \(w\).
\end{lemma}
\begin{proof}
Put \(u=2w,\ L=\ell+1\). Write \(\mathcal P\) for a proposed
path of \(\ell\) clusters of width \(u\), with first inputs \(A\)
and last outputs \(Z\). It suffices to prove that for every vertex
set \(X\) of size less than \(w\) there is a \(Z\)--\(A\) walk in
\[
 D-X-\bigl(V(\mathcal P)\setminus(A\cup Z)\bigr).
\]
Indeed, Menger in this exterior graph gives \(w\) disjoint returns.
Trim each to its first hit of \(A\) and last preceding hit of \(Z\)
to ensure that its interior misses \(\mathcal P\). Restrict the first
and last port sets to the return endpoints and each forward join to
any \(w\) of its paths. The clusters remain well-linked.

Absorb joins up to their last arcs into preceding clusters, taking
the tails as new outputs. This preserves well-linkedness and leaves
single-arc joins. Fix \(W\) disjoint tracks through this base,
identifying the ports at every interface by their track labels.
Make the returns (rows) minimal relative to both base and tracks.
We shall use the following direct closure criterion. If a new path
\(\mathcal P\) is contained in an interior interval of the base, with
\(A,Z\) on its first input and last output interfaces, and \(u\) rows
miss \(\mathcal P\), link \(Z\) to their starts through the later
base and their ends to \(A\) through the earlier base. These two
linkages are disjoint, and both miss \(\mathcal P\) except at their
ends. Concatenating with the rows gives \(u\) exterior walks of
vertex congestion at most two: each vertex belongs to at most one
row and at most one path of the two connecting linkages. Fewer than
\(w\) deletions kill at most \(2(w-1)<u\) walks, proving the
criterion.

Take \(B,R\) from Lemma~\ref{dense} at \(u,\ell,\delta=1/(128u)\). Put
\[
 \epsilon=2^{-14}/u,\quad K=64L/\epsilon,\quad P=16K,\quad
 r=4R,\quad W=2^{20}Pr,\quad q=\lceil\log_2 W\rceil .
\]
Here \(R=O((uL)^3\log^2(2uL))\) and \(R\ge2^{26}uL/\epsilon^2\).
In each block of \(q\) clusters Section~\ref{start} gives a random
path with independent uniform track labels at its ends and load at most \(2/W\).

\emph{Four blocks per cluster.}
Consider four successive blocks, possibly separated by gaps. In each
block retain a family of paths of probability mass at least
\(1-1/64\), measured in its original routing law; do not renormalize.
Forbid at most \(W/8\) track labels across each gap. Use the union
of retained paths and the permitted track segments through the gaps.
At each end of a block all but at most \(W/8\) labels are good,
meaning that the conditional lost mass is at most \(1/8\).
We show that appropriate \(u\)-sets of ports on the first input and
last output interfaces give a well-linked cluster.

In the first block let the targets be the permitted output labels
that are good inputs of the second block, so there are at least
\(3W/4\) targets. Give each good input a private source leaf, with a
single arc to that input. Choose \(u\) leaves greedily. In the union
of retained paths and leaves require for the chosen set \(A_0\) that
\[
 f(Y)=|N^+(Y)\setminus Y|-|Y\cap A_0|\ge0
 \qquad\text{if \(Y\) contains at most \(32u\) targets.}
\]
This holds for the empty choice. An unused leaf is barred precisely
when it lies in such a set with \(f=0\). If \(16u\) good unused
leaves are barred, unite a witness for each of them. The function
\(f\) is submodular, since the size of the closed out-neighbourhood
is a coverage function and the subtracted terms are modular.
At each union step the intersection with the new witness has at most
\(32u\) targets, so the invariant implies \(f\le0\) on the union.
The resulting set \(Y\) contains at most \(512u^2\) targets and has
\(|N^+(Y)\setminus Y|\le |A_0|\le u\). From each of the \(16u\)
barred leaves, paths to targets outside \(Y\) have retained
conditional mass at least \(3/4-512u^2/W-1/8>1/2\), by independence
of the original end labels. Their total unconditional mass is more
than \(8u/W\). Every such path must meet the out-boundary of \(Y\),
which consists of at most \(u\) vertices of load at most \(2/W\).
This is impossible, so fewer than \(16u\) good unused leaves are barred
at each step.

Fix fewer than \(j\le u\) deletions in the base. From any \(j\)
chosen leaves more than \(32u\) targets are reachable in the first
block: otherwise the reachable set would contain the \(j\) leaves,
with out-boundary contained in the deletion set, violating the
invariant. At most \(u\) of the target-to-second-block track
connections fail. By the load bound, deletions destroy mass at most
\(2(u-1)/W\) in the second block, so at most \(16u\) input labels
lose more than \(1/8\) additional conditional mass. Some reachable
target thus leads to a good input of the second block from which at
least \(3W/4\) output labels are reachable. Apply the reverse argument
to the third and fourth blocks, choosing the final \(u\) outputs so
that at least \(3W/4\) inputs of the third block can reach any \(j\)
of them. These two sets have at least \(W/2\) common labels; after
forbidden tracks and deletions, one intact track across the middle
gap remains. Menger gives the desired linkages for all equally sized
subsets of the chosen ports. The artificial leaves can then be removed.

When two such clusters are joined, their adjacent port sets can be
chosen simultaneously, using the same track labels one at a time.
At most \(3W/8+32u\) labels are forbidden, bad at either end, or barred
by either greedy invariant, in addition to the previous choices.
The same argument permits a prescribed forbidden set of size \(W/8\)
at either outer interface. Finally, with no deletions every good
input of a four-block cluster reaches at least \(5W/8\) targets in
its first block and hence every good output of the cluster, by the
middle-gap argument (now using the symmetric reachability from the
last block). This last statement uses the entire retained subgraph,
not just paths between the selected ports.

\emph{Time intervals.}
Use the chain \((U_t)\) for rows relative to the base. Let \(\tau_i\)
be the first \(t\) with more than \(r\) inputs of cluster \(i\) in
\(U_t\). Then all but \(r\) outputs are inside: otherwise a linkage
from \(r+1\) inside inputs to \(r+1\) outside outputs must meet the
boundary in \(r+1\) vertices. The assertion is immediate if \(U_t=V\).
At most \(r\) tracks meet the boundary, and at most \(r\) have their
output in cluster \(i\) outside \(U_t\). On every other track the
sublevel is a suffix, so all but \(2r\) tracks stay inside to the
right. At time \(\tau_i-1\) at most \(r\) inputs are inside and at
most \(r\) tracks meet the boundary; all other tracks stay outside to
the left. In particular \(\tau_i\) is nonincreasing, since \(W-2r>r\).

For an interval \([i,j]\) take the time range \([\tau_j,\tau_i]\)
with vertex set \(H=U_{\tau_i}\setminus U_{\tau_j-1}\). Throughout
its strict interior all but \(4r\) tracks lie in \(H\). Forbid the
exceptions for joins. For any routing block in the strict interior,
its endpoints fail to lie in \(H\) with probability at most \(8r/W\).
A path with both ends in \(H\) that leaves \(H\) must either leave
\(U_{\tau_i}\), or enter and subsequently leave \(U_{\tau_j-1}\).
In either case it hits one of the two chain boundaries. Their total
size is at most \(2r\), and vertex load is at most \(2/W\). Thus
confinement costs at most \(12r/W\) in mass.

Flank \(P\) middle blocks by two gaps and then two outer intervals,
each with \(w\) bands of \(\ell+2\) four-block clusters. Each gap
holds three groups of \(\ell\) such clusters and a spare original
cluster after the second group. Pad each outer interval, gap, middle
block and the whole base by one cluster at each end. Thus
\(p=(P+24\ell+8w(\ell+2))q+2P+12=O(P\log W)\).

If \(\tau_i=\tau_j\) for a gap \([i,j]\), build its three groups
in \(H\), using the four-block construction with confinement and
permitted tracks. Every vertex in the groups has that same time.
Unless the direct closure criterion applies to an outer group, at
least \(r-2(u-1)\ge u\) rows hit both outer groups. The two hits on
such a row occur in base order: all arcs between them have constant
time and hence are base arcs, which never go backwards between
clusters. In particular the row traverses the spare cluster and
contains one of its outputs. Link the middle group's last outputs
through the later base to \(u\) such spare-cluster outputs, then
follow the corresponding row suffixes to the original first inputs.
These suffixes miss the middle group: while at the common time they
follow base arcs forwards, and after a strict time increase they
cannot return to that time. Link from the row ends through the
earlier base to the middle group's first inputs. The two connecting
linkages are disjoint from each other and avoid the middle group
internally. Their intersections with row suffixes need not be
prescribed: as in the direct closure criterion, each vertex lies
on at most one connecting path and at most one row suffix. Thus
the resulting walks have congestion at most two.
This gives exterior returns by Menger.

Henceforth neither gap has a singleton range. By monotonicity of
\(\tau_i\), the two outer time ranges and the time range \(S\) of
the entire middle are pairwise disjoint. Build each band in its own
outer range. In its central \(\ell\) clusters keep the union of all
paths from selected inputs to selected outputs, and their joins.
Every vertex of this central path is reachable from one of its first
inputs and can reach one of its last outputs. Keep the entire
four-block subgraphs at the two ends of each band, so that any good
input at the first end can reach every chosen output of the first
cluster, and every chosen input of the last cluster can reach any
good output at the last end. Bands on either side are disjoint,
since their original base intervals are disjoint.
Retain rows hitting every central path in all \(2w\) bands. If an
individual central path missed \(u\) rows, the direct closure criterion
would apply; thus fewer than \(2wu\) rows are discarded.
Keep tracks satisfying the three range conditions, missing their
boundaries and good at every band end. The three ranges exclude at
most \(3(4r+2r)=18r\) tracks. At each of the \(4w\) band ends at
most \(96r\) labels are bad by the confinement bound and Markov's
inequality. Thus more than \(2R\) rows and \(31W/32\) tracks remain.
On retained tracks the two sublevels bounding \(S\) are suffixes;
on rows they are prefixes. Moreover each retained row hits both
outer ranges, so its passage through \(S\), possibly empty, lies
after its hits in the right bands and before its hits in the left
bands. Each retained track traverses these regions in the opposite
order.

\emph{The middle.}
The sublevels defining \(S\) are suffixes on retained tracks and
prefixes on rows. Their difference is one piece, possibly empty on
a row. If \(R\) rows each meet at least a fraction \(\delta\) of the
tracks there, Lemma~\ref{dense}(2) with \(c=r\) gives the desired
path and \(u\) opposite pieces in reserve, since at least \(4Br/L\)
tracks remain.

Otherwise take \(R\) sparser rows. Drop tracks meeting more than
\(16\delta R\) of them, leaving over \(29W/32\) by counting pairs.
Confine each middle block's paths to its own time range. Keep
\(4K\) singleton ranges if possible. Otherwise take alternate
nonsingletons to obtain \(4K\) disjoint ranges, since consecutive
ranges overlap only at endpoints. Tracks see the blocks in base
order, rows in increasing time with ties in base order by forward motion.

Give each family its own threshold \(\lceil\epsilon N\rceil\), where
\(N\) is its size. Stop each path when it first meets that many
distinct pieces of either family, breaking ties arbitrarily. If \(K\)
blocks each have stopped mass at most \(1/256\), reserve \(u\) random
rows. Discard tracks and unstopped paths they hit in \(S\).
The expected track loss is at most \(u\delta W\), and each unstopped
path is lost with probability at most \(u\epsilon\). By Markov the
probabilities of losing over \(W/32\) tracks or over \(1/256\) mass in
at least half the blocks are at most \(32u\delta\) and \(512u\epsilon\).
Their sum is below one. We have \(K/2\ge4\ell\) blocks with total
loss at most \(12r/W+2/256<1/64\) each, and at least \(7W/8\) tracks.
Use only these tracks for joins and for the two ends of the new
path. The same greedy choice applies at the ends, with at most
\(W/8\) labels forbidden. Four blocks per cluster give the path
missing the reserve.

Otherwise over \(3K\) blocks have stopped mass above \(1/256\).
In \(K\) of them mass at least \(1/512\) stops on the same family
of \(N\) lines. In each block, condition the original routing law on
the event \(\mathcal E\) of confinement and stopping on this family
(with ties resolved as above), of probability at least \(1/512\).
Weight each stopped prefix by its conditional probability times
\(E=W/1024\). Since a prefix is part of its sampled path, the load
is at most \(E(2/W)/\Pr(\mathcal E)\le1\). Reserve \(u\) random opposite
pieces. A line meets at most a \(16\delta\) fraction of the
opposite family, a stopped prefix at most \(2\epsilon\) by rounding.
Erase lines meeting a reserve anywhere in \(S\), and prefixes
meeting a reserve. For each surviving line designate the span from
its first to its last meeting with surviving prefixes in a block, if
any. Define that window as the union of the surviving prefixes and
these spans. For track lines the windows lie in disjoint base blocks.
For row lines in nonsingleton ranges they lie in disjoint time
ranges, and in singleton ranges the spans stay in their respective
base blocks since constant-time row arcs are base arcs. In each case
a line meets a window exactly in its designated span, if it meets
it at all. The common order along the lines therefore gives precisely
the window hypotheses of Lemma~\ref{grow}; it also keeps strict
entry prefixes and exit suffixes clear of the selected windows and
joins. All spans lie in \(S\). Each prefix originally meets at least
\(\epsilon N\) lines.
By the union bound the expected surviving weight of entries is at least
\((1-16u\delta-2u\epsilon)KE\epsilon N>KE\epsilon N/2\).
Fix a choice exceeding the latter bound.

Apply Lemma~\ref{grow} at width \(u\) with \(t=\epsilon N/8\),
allowed by \(N,W\ge R\). Each selected line contributes at most \(E\)
per window, so the second alternative gives total weight at most
\[
 4LNE+K(tE+128uLN^2/t)
 \le (1/16+1/8+1/64)KE\epsilon N < KE\epsilon N/2,
\]
a contradiction.
The first gives the path with \(u\) opposite pieces in reserve.

\emph{Returning.}
In each of the three middle constructions we obtained a new path
\(\mathcal P\subseteq S\) of width \(u\), whose first inputs and
last outputs lie on distinct members of the same family (tracks or
rows) at each end. In \(S\) their strict entry prefixes and exit
suffixes miss \(\mathcal P\); there are also \(u\) members of the
opposite family whose portions in \(S\) miss \(\mathcal P\). In the
low-stopped-mass case these properties follow from the use of base
block interfaces and permitted tracks; in the other two cases they
are the end-segment properties of Lemmas~\ref{dense} and \ref{grow},
respectively. All these members are retained full paths.

Fix \(X\) with \(|X|<w\). Each of the entry, exit and reserve
families consists of \(u\) disjoint full paths, so choose an intact
one from each, denoting them by \(P_{\rm in},P_{\rm out},P_{\rm res}\).
On each side choose an intact band, possible because there are \(w\)
disjoint bands on that side. In an intact band there is a directed
walk from any retained track's input at the first band cluster to
any retained row's hit in the central path: the track input is good,
so the first cluster reaches the appropriate central input, and the
central path reaches the hit. Similarly, from a row hit there is a
walk through the central path and the last cluster to any retained
track's output at the last band cluster. These walks stay in the
band's outer range and avoid \(X\).

If the end ports of \(\mathcal P\) lie on tracks, follow
\(P_{\rm out}\) to the right band, switch there to the row
\(P_{\rm res}\), follow it to the left band, and switch there to
the track \(P_{\rm in}\), which leads to its first input of
\(\mathcal P\). If the ports lie on rows, follow \(P_{\rm out}\)
to the left band, switch to the track \(P_{\rm res}\), follow it to
the right band, and switch there to the row \(P_{\rm in}\), which
leads to its first input of \(\mathcal P\). The directions of all
these concatenations follow from the opposite orders of the outer
ranges on rows and tracks. In particular, the outgoing and incoming
parts are suffix and prefix, respectively, at the selected ports.
The two switches are outside \(S\); the only parts of the walk in
\(S\) lie in the exit suffix, reserve portion and entry prefix.
They avoid \(\mathcal P\) except at the starting and ending ports.
Thus the required exterior walk exists for every \(X\), and the
Menger argument at the start of the proof finishes the construction.
\end{proof}

\section{Extracting the grid}\label{extract}
\begin{lemma}\label{last}
For each \(k\ge2\) there are \(w=O(k^2)\) and \(\ell=O(k^4)\)
such that every cycle of well-linked sets of width \(w\) and
length \(\ell\) contains \(G_k\) as a butterfly minor.
\end{lemma}
\begin{proof}
Put \(p=k+1,\ w=N=2^{18}p^2,\ Q=2^{22}p^2\) and
\(\ell=1+7k(k-1)Q/2\). Reserve one cluster for returns.
Concatenate full linkages through the rest into \(N\) reference
paths labelled by \([N]\). Outside any interval we can link any
equal numbers of its exits and entrances using the reserved cluster.

In a cluster draw a jump \(i\to j\) on a chosen set of references if
\(i\ne j\) and a path goes from \(i\) to \(j\) internally missing the
set. Tracing paths from inputs to outputs proves strong connectivity.
Each jump traces a walk in the full jump graph internally avoiding
the chosen set.

\emph{Forcing a contact.}
Extend \(p\) disjoint wires from any placement. Within \(Q\) clusters
seek a jump on the occupied references from one specified wire to
another while all follow references in that cluster. Suppose we fail.
At each interface and for each occupied \(p\)-set \(S_0\), record
the attainable ordered positions of the two specified wires in
\(S_0\), obtained by all disjoint routings from the initial placement.
Under the fixed reference labels a record is contained in the next
record for the same set, by straight routing. Pair the clusters.
Fewer than \(p^2\) pairs strictly increase the maximum record size.
In each other pair the first cluster transports a largest record to
every \(p\)-set by well-linkedness, using one linkage for each target
set. Hence after this cluster all records have the same positive
size. Across the second cluster, called a test, straight routing
and equality of the maximum sizes show that every record stays fixed.
The size is below \(p(p-1)\), for a full record and any jump on its
set would give the contact. More generally every routing at a test
induces a bijection of the two endpoint sets that carries one record
onto the other, by inclusion and equality of sizes.

At a test, sliding a pebble to a vacant neighbour in the underlying
full jump graph preserves records. One direction moves that wire
alone and equality permits inversion. Thus slides cannot connect all
labelled placements. Since the graph is connected and \(N\ge p+2\),
\cite[Lemma~4.9]{Bowler} gives a cycle or a path missing at most
\(p\) vertices with internal degrees two and every edge a bridge.

Order the bare path, extending the order beyond each end by distance
outwards, breaking ties arbitrarily. Every vertex outside the path
lies on one side or the other, because the path's internal vertices
have degree two and its edges are bridges. For any placement, slide
the pebbles on each side onto the path, nearest first and in the
chosen tie order (rightmost first on the left side, leftmost first
on the right). A shortest path to that end is clear of other
remaining pebbles. The occupied vertices of the bare path can always
be shifted to make space at the end in question, since it has more
than \(p\) vertices. This preserves the order of the pebbles as
initially ranked. Compact them to the first \(p\) positions, still
in order. Thus all \(p\)-sets have the same record \(R\) in ranks.
On a cycle slides compact and rotate the pebbles, preserving cyclic
order, so ranks can be taken from any cut and the rank record is
invariant under cyclic rotation. Orient the cycle along a spanning
directed cycle. Such a direction exists: if one arc of a direction
is missing, strong connectivity forces a path the other way around
that edge, and the opposite arc on the edge itself exists by the
underlying cycle assumption.

\emph{Common positions.}
On the path place the occupied set on \(p\) consecutive vertices of
the bare path. A recorded pair of adjacent ranks could then occupy
a bridge, which carries both jumps, giving the contact. On a cycle
use \(p\) consecutive vertices of the directed cycle; forward
adjacency is likewise impossible, including across the cyclic cut
by rotation invariance. Thus if a cyclic rank record contains an
adjacency, it contains all backward adjacencies and no forward one.
Keep \(2^{19}p^2\) tests all with or all without adjacency.

Straight routing carries any recorded pair on a fixed \(p\)-set
to the same two labels at every later test, possibly at new ranks.

With adjacency the cyclic orders agree. The open forward interval
from \(x\) to \(y\) loses at most \(p-3\) labels in a later order.
Otherwise on \(x,y\) and \(p-2\) lost labels straight routing turns
a backward adjacency into a forward one. Interchange \(x,y\) to
bound gains. Forward distances change by less than \(p\), so their sum around
any triple cannot change between \(N\) and \(2N\), since \(3p<N\).
The cyclic order is determined by which of these two sums occurs.

Without adjacency compare the first linear order (cut a cycle
arbitrarily) with a later one. For each of the two end sets of \(4p\)
labels in the first order choose a quarter of the later order
containing at least \(p\) of them. Trim \(p+2\) places from each
end of an unchosen quarter. Call its labels outside both first-order
end sets middle; there are at least \(N/8\). The trimming also excludes
all vertices outside the later bare path in the path case.

For two middle labels \(x<y\) in the first order, fewer than \(p\)
labels strictly between them fall outside their later open interval.
Otherwise take any recorded ordered pair in the first rank record.
Place its smaller and larger ranks on \(x,y\), respectively, with
the direction prescribed by that pair. Fill the intervening ranks
from the exceptional labels, and the outer ranks from the two
first-order end sets in the chosen later quarters. All the added
labels lie outside the later interval, making the recorded pair
adjacent in the later order by straight routing, a contradiction.
Thus middle labels spaced at least \(4p\) apart retain betweenness.
Indeed, if for \(x<y<z\) the label \(y\) falls outside the later
interval \(xz\), one of the later intervals \(xy,yz\) is disjoint
from \(xz\). Each of these two disjoint intervals would have to
contain all but fewer than \(p\) of the same at least \(4p-1\)
first-order intervening labels, which is impossible.

Partition the first order into 64 equal blocks. Since there are at
least \(N/8\) middle labels, their span contains a whole block.
Some block is so contained for at least \(1/64\) of later tests.
In its first \(512p^2\) positions take the \(4p\) residue classes
modulo \(4p\). By the interval bound on the extreme middle labels,
fewer than \(p\) positions in the block fail to be middle: every
label between the extremes in both orders belongs to the trimmed
quarter and is outside the first-order end sets. Therefore at least
three quarters of the residue classes consist entirely of middle
labels in each such test. Averaging gives a fixed class of \(128p\)
labels entirely middle in at least three quarters of these tests.
Preservation of betweenness makes its order agree up to reversal.
For agreeing cycles take any \(128p\) labels in cyclic order.

Redraw jumps on this list, now forbidding internal visits to any
listed reference. Each jump traces a walk in the original full jump
graph internally avoiding the list. In the path case trimming keeps
all listed labels on the bridge path, so only consecutive labels
can be adjacent and strong connectivity makes the path bidirected.
In the cycle case only cyclic neighbours can be adjacent. A strongly
connected digraph of this form either contains a full directed cycle
or is a bidirected path obtained by omitting one edge of the cycle:
if a clockwise arc is missing, all the other counterclockwise arcs
must exist, and a missing counterclockwise arc can only be on that
same edge. In the latter case one of the two fixed halves of the
list is bidirected. With two halves and two cycle directions,
over \(500p^2\) tests share a bidirected half or a cycle direction.

\emph{Ranks of the returns.}
Put \(m=20p\). At a test any linkage from \(m\) inputs to \(m\)
outputs induces a rank permutation \(\pi\), with ranks in the
order of that test. Every restriction to \(p\) paths, ranked anew,
preserves its common rank record \(R\), as does its inverse.
Let \(a<b\) be the images of consecutive sources. Adjoin \(a\) or
\(b\) to a fixed set of \(p-1\) other images, omitting both \(a,b\).
In the two restricted source orders all common sources have the same
ranks, and the exchanged sources have the same rank as each other.
Consequently the two restricted permutations, composed using the
inverse of the first, induce the rank permutation moving \(a\)
past exactly the selected intervening positions to \(b\); it preserves
\(R\). The following argument is local to a test, so the records
need not agree between different tests.

Suppose one image is central (ranks \(2p+1,\ldots,m-2p\)) but
\(b>a+1\). For \(p\le a<b\le m-p+1\), choose one intervening
position and split the other \(p-2\) positions arbitrarily below
\(a\) and above \(b\). This gives all adjacent transpositions.
If \(a<p\), then \(b\) is central, so there are enough intervening
and higher positions to choose \(j-1\) and \(p-j\) of them,
respectively, for every \(1\le j\le p\). This gives all prefix
rotations. The case \(b>m-p+1\) is the reflection of this argument. Conjugating the first swap by powers of the full rotation
gives all adjacent swaps. Thus the symmetric group preserves \(R\),
impossible since \(R\) is nonempty and proper on ordered distinct pairs.
Hence the images are consecutive. The argument applies to
\(\pi^{-1}\) as well. For central \(i\) with \(1<\pi(i)<m\) it gives
\(\{\pi(i-1),\pi(i+1)\}=\{\pi(i)-1,\pi(i)+1\}\).

Fix \(m\) consecutive positions on the common half or cycle. At
the first and last selected tests the induced orders agree with
this list up to reversal; for a cycle choose the cut accordingly.
The rank conclusion is unaffected by reversing either order.
Outside the span from the first to the last selected test, take
\((m-1)^2+1\le N\) disjoint returns from the last test's output
interface to the first test's input interface. By Erd\H{o}s--Szekeres
\cite{ES}, retain \(m\) whose pairing is monotone in the two orders.
Link their ends at the first test to the fixed \(m\) outputs there,
and link the fixed \(m\) inputs at the last test to their starts.
Central ranks of the return endpoints at one end correspond to
central ranks at the other. Apply the rank observation to the
first linkage and the inverse of the last. Omit at most four
central returns mapped to an extreme rank of the fixed list.
In every remaining run of consecutive central returns, the ranks
on the fixed list differ by one at both ends, hence are monotone
by injectivity. Some run has length at least
\((m-4p-4)/5>2k\). Retain \(d\) consecutive returns, \(d=k\) if
the resulting pairing of fixed-list positions is increasing and
\(d=2k\) if decreasing. Thus the selected entrance and exit
positions each form an interval of \(d\) positions on the common
list, with the return pairing either the identity or reversal in
ranks. Construct the internal rows from the entrance block to the
exit block in rank order.

\emph{The columns.}
Follow references between jumps. On the bidirected path form
\(2k\) columns on the first \(k\) stationary rows, alternately
forwards and backwards. Join \(k-1\) jumps in successive tests
along the intermediate rows.

On the directed cycle perform \(k\) rounds. Form a forward column
as above, then advance all \(d\) rows by \(k\) places. Row \(i\)
waits \(d-i\) tests then advances once per test for \(k\) tests.
Its next position is vacant when it moves: the preceding moving
row has already advanced, or, for the leading row, there is the
unoccupied remainder of the cycle. The pairs of references used
for simultaneous jumps are disjoint. Their jump paths cannot meet,
since splicing two at an intersection would give a jump between
nonconsecutive labels of the common list, a chord. On row \(k\)'s old
reference take a reverse column from its departure to the arrival
of row one. Row \(i<k\) arrives at step \((d-i)+(k-i)\) and leaves
in the next, giving the order \(k,\ldots,1\).

The reverse column on the old reference meets only the first \(k\)
rows: all other rows are ahead of that reference, and no row moves
as far as the length of the common cycle in this round. The occupied
segments on that reference occur in the stated reverse order, with
no overlap between the rows. All columns use separate successive
test intervals, and at each unused cluster all rows follow their
current references. In either case translate the block to its exits
one step at a time, leading row first, forwards on a cycle (in the
appropriate direction on a path). The entrance and exit linkages
use the first and last tests only. Including both ends we use at
most \(2+k(2k+d-2)+128dp<500p^2\) tests. Returns close rows singly
or pair row \(i\le k\) with row \(2k+1-i\). In the latter case the
second half of the rows contains no column contacts, so the first
\(k\) rows still represent \(k\) distinct directed cycles with all
column contacts in their prescribed order.

\emph{A spare wire.}
Use wires \(1,\ldots,k,*\), allowing \(Q\) clusters per prescribed
contact and continuing straight after each success. If any contact
fails, the preceding construction gives a grid in that block and the
returns outside its selected tests. Otherwise fix all wires and
contact paths before choosing swaps; wire labels denote slots, not
row identities. Form \(2k\) columns by joining \(k-1\) successive
contacts along the numbered wires in alternating orders. Then offer
adjacent swaps in bubble sort order, prescribing
\(A\to *, B\to A, *\to B\) per swap. Taking all three contacts moves
rows into vacant slots, exchanges the two rows and frees the spare
slot again; taking none preserves their positions. Disjointness follows
since the jumps internally miss all wires. This uses
\(2k(k-1)+3\binom{k}{2}\) contacts. The numbered end slots are fixed,
independently of the swaps. Choose a return linkage through the rest
of the cycle, mapping exit \(j\) to entrance \(\rho(j)\). Sort the rows
by desired exit slots \(\rho^{-1}(i)\), so the returns close them
individually without changing the earlier columns.

In either construction the \(k\) closed row cycles are disjoint,
and the \(2k\) columns occupy disjoint successive intervals. Each
column meets each row cycle in exactly one directed segment, possibly
a vertex, with these segments occurring alternately in the two
row orders. Keep only the row cycles and columns. Each nontrivial
common segment can be contracted from its start by unique outgoing
arcs, since a column has no other departure from that segment before
its end. Suppressing the remaining subdivisions yields \(G_k\) by
butterfly contractions.
\end{proof}

\begin{proof}[Proof of Theorem~\ref{main}]
Take \(w,\ell\) from Lemma~\ref{last}, then \(r,W,p\) from
Lemma~\ref{closing}. Use Lemma~\ref{first} with \(h=10k^2\) and
\(b=R\) of Lemma~\ref{dense} at \(W,p,\delta=1/(10^3h)\).
Splitting each crossing of \(G_k\) into an in-vertex and an out-vertex
joined by an arc gives a digraph of maximum total degree three with
\(4k^2\) vertices and \(6k^2-2k\) arcs contracting to \(G_k\).
Thus the first outcome suffices. In the second, Lemma~\ref{dense}(1)
gives a path of width \(W\) on \(p\) clusters with \(W\) disjoint
exit suffixes to \(T\) and \(W\) disjoint entry prefixes from \(T\).
After \(z<r\) deletions at least \(W-z>z\) suffixes and prefixes
survive on each side. If their surviving terminal sets in \(T\)
intersect, concatenate at a common terminal. Otherwise link
\(z+1\) of the surviving terminals on each side in the original
graph; one of the disjoint linking paths avoids the deletion set.
This supplies a walk from last outputs to first inputs after every
such deletion. Menger gives \(r\) disjoint returns, not necessarily
exterior to the base, hence the grid by Lemmas~\ref{closing} and
\ref{last}.

Put \(X=\log(2k)\). Since \(w\ell=O(k^6)\), Lemma~\ref{closing}
gives \(W=O(k^{24}X^2)\) and \(p=O(k^6X)\).
The formula for \(R\) in Lemma~\ref{dense} gives
\[
 b=O\bigl(W(p+1)^3\delta^{-2}\log^2(2(p+1)/\delta)\bigr)
  =O(k^{24+18+4}X^{2+3+2})=O(k^{46}X^7).
\]
Thus Section~\ref{start} supplies the required linked set for
\(F(k)=3\lceil C_0 b^2\log(2b)\rceil=O(k^{92}X^{15})\).
\end{proof}

\paragraph{Cycle packing and covering.}
As in \cite[Section~14.1]{CILNS}, the inequality
\(\tau(D)\le(\dtw(D)+1)\nu(D)\) and the fact that butterfly
contractions do not create disjoint directed cycles of length at
least two give a quantitative consequence of Theorem~\ref{main}.
If \(\nu(D)\ge1\), then \(D\) has no butterfly minor
\(G_{\nu(D)+1}\), so \(\dtw(D)+1<F(\nu(D)+1)\). Consequently
\[
 \tau(D)\le \nu(D)F(\nu(D)+1)
 =O\bigl((\nu(D)+1)^{93}\log^{15}(2\nu(D)+2)\bigr).
\]
The acyclic case is immediate. The two facts used here are also proved
in \cite[Lemmas~14.5 and 14.7]{CILNS}. If loops count as cycles, delete their
supporting vertices first; their singleton cycles pay for these vertices
in the same bound.

\paragraph{Acknowledgements.}
OpenAI Codex and ChatGPT assisted with the research and writing.

\urlstyle{same}

\end{document}